\documentclass[11pt,reqno]{amsart}
\newif\ifshowedits
\showeditstrue
 \usepackage{amsmath,amsfonts,amssymb,amsthm,mathrsfs}

\usepackage{bm}
\usepackage{esint}
 \usepackage{hyperref}
 \usepackage{color}
\definecolor{proofblue}{RGB}{0,74,163}
\definecolor{wordpurple}{RGB}{128,38,126}
\DeclareRobustCommand{\mathfix}[1]{{\ifshowedits\color{proofblue}\fi#1}}
\DeclareRobustCommand{\wordfix}[1]{{\ifshowedits\color{wordpurple}\fi#1}}
\usepackage{graphicx}
\usepackage{graphics}
\usepackage{geometry}

 \newtheorem{theorem}{Theorem}[section]
 
 \newtheorem{corollary}[theorem]{Corollary}
 \newtheorem{proposition}[theorem]{Proposition}

 \theoremstyle{definition}
 \newtheorem{definition}[theorem]{Definition}

 \newtheorem{remark}[theorem]{Remark}

\numberwithin{equation}{section}

\newcommand{\di}{\mathop{}\!\mathrm{d}}

\newcommand{\meas}{\mathfrak{m}}

\DeclareMathOperator{\dist}{\mathsf{d}}

\DeclareMathOperator{\RCD}{RCD}

\newcommand{\haus}{\mathscr{H}}
\DeclareMathOperator{\supp}{supp}

\begin{document}

\title[Spectral convergence]{Spectral convergence of the Hodge Laplacian on one-forms with Ricci curvature bounded below} 
 
\author{Shouhei Honda} 
\address{Graduate School of Mathematical Sciences
, University of Tokyo, Tokyo, 153-8914, Japan}
\email{shouhei@ms.u-tokyo.ac.jp}

   \thanks{The author acknowledges support from the Grant-in-Aid for Scientific Research (A)
(25H00586)
 and the Grant-in-Aid for Transformative Research Areas (A) (22H05105). }

\begin{abstract}
    In this short note, we prove the spectral convergence of the Hodge Laplacian on one-forms with respect to non-collapsed Gromov-Hausdorff convergence with Ricci curvature bounded from below. This confirms the one-form case of a conjecture raised by the author.
\end{abstract}

\maketitle

%\tableofcontents

\section{Introduction}
\subsection{Main results}
A main result of the paper is the following.
\begin{theorem}[Mosco convergence of Hodge energy]\label{thm:spectral intro}
    Let $(M_i^n,g_i)$ be a sequence of complete Riemannian manifolds with $\partial M^n_i=\emptyset$ and $\mathrm{Ric}^{g_i}\ge -(n-1)$, and let $(X, \dist)$ be the non-collapsed pointed Gromov-Hausdorff limit metric space. Then the Hodge energies on $M^n_i$ defined by
    \begin{equation}
        \mathcal{E}_{i}(\omega):=\int_{M^n_i}\bigl(|d\omega|^2+|\delta \omega|^2\bigr)\di \haus^n
    \end{equation}
    Mosco converge to the Hodge energy $\mathcal{E}$ on $(X,\dist,\haus^n)$. 
\end{theorem}
Let us introduce immediate consequences of the result above.

By the proof of \cite[Theorem 2.4]{KuwaeShioya} (see also \cite[Corollary 2.6.1]{Mosco}), we obtain the following, where we denote by $h^{H, 1}_t$ the heat flow associated with the Hodge energy on one-forms.
\begin{corollary}[Convergence of heat flows]
    In the same setting as in Theorem \ref{thm:spectral intro}, $h_{i, t}^{H,1}\omega_i$ $L^2$-strongly converge to $h^{H,1}_{t}\omega$ for any $t>0$ whenever $\omega_i$ $L^2$-strongly converge to $\omega$ on $X$.
\end{corollary}
A standard min-max argument with the theorem above and an $L^2$-strong compactness result (see Proposition \ref{prop:compact}) allows us to conclude the following. This answers a part of \cite[(Q 5.4)]{HondaSpec} concerning the Hodge Laplacian on one-forms.
\begin{corollary}[Spectral convergence]\label{cor:spec}
In the same setting as in Theorem \ref{thm:spectral intro}, we furthermore assume that $X$ is compact (then $M_i^n$ are compact for all large $i$). Then the spectral convergence of the Hodge Laplacian $\Delta^{H, 1}$ on one-forms holds. In particular,
    \begin{equation}
        \lambda^{H,1}_k(M_i^n,g_i) \to \lambda^{H,1}_k(X, \dist),\quad \text{for any $k \ge 1$,}
    \end{equation}
where the eigenvalues are counted with multiplicity, including zero. Moreover, after passing to a subsequence, the corresponding $L^2$-normalized eigen-one-forms $H^{1,2}_H$-strongly converge to a corresponding eigen-one-form on $X$.
    \end{corollary}
    It is also known that an analogue of the corollary for a higher degree, namely $\Delta^{H,k}$ for some $k \ge 2$, fails. See \cite{HondaSpec}.
    
    Finally let us mention a relationship with a conjecture about a spectral gap of $\Delta^{H,1}$:
    Let $(M^n, g)$ be a closed Riemannian manifold of dimension $n$ with $\mathrm{Ric}^g \ge -(n-1)$, $\mathrm{diam}(M^n) \le d$ and $\haus^n(M^n) \ge v>0$. Then, it is conjectured that for the first positive eigenvalue $\mu_1$ of $\Delta^{H,1}$, we have
    \begin{equation}\label{eq:spectral}
        \mu_1(M^n,g)\ge \tau(n, d, v)>0.
    \end{equation}
See \cite[Conjecture 2.6]{HondaMondino}. It should be emphasized that 
(\ref{eq:spectral}) for all $n,d,v$ is equivalent to $b_1(X)=b^{H,1}(X)$ for every non-collapsed compact Ricci limit space $X$, because of the following observation:
By \cite{SormaniWei,PanWei,Serg}, $b_1(M_i^n)=b_1(X)=:b$ for all large $i$ in Corollary \ref{cor:spec}. Thus $b_1(X)\le b^{H,1}(X)$, where $b^{H,1}(X)$ denotes the dimension of the space of harmonic one-forms. Since Corollary \ref{cor:spec} yields $\mu_1(M_i^n,g_i)\to\lambda^{H,1}_{b+1}(X,\dist)$, by Gromov's compactness, we obtain the desired equivalence.
\subsection{Known techniques and issues}
In order to simplify our explanations, let us focus only on Corollary \ref{cor:spec}, and let us explain the main difficulty in its proof.

First, for any \textit{test} 1-form $\eta$ on $X$, applying functional analysis with respect to the measured Gromov-Hausdorff (mGH) convergence (see for example \cite{Honda2, Honda3} for Ricci limit spaces and \cite{AmbrosioHonda, AmbrosioHonda2} for RCD spaces), it is not hard to find fine approximations $\eta_i$ on $M_i^n$ to $\eta$. In particular, we know the upper semicontinuity of eigenvalues:
\begin{equation}
    \limsup_{i\to \infty}\lambda_k^{H,1}(M^n_i,g_i)\le \lambda_k^{H,1}(X, \dist),\quad \text{for any $k \ge 1$.}
\end{equation}
Namely, the hard part was to prove the lower semicontinuity.

For a fixed $k \ge 1$, take an eigen-1-form $\omega_i$ of the eigenvalue $\lambda_k^{H,1}(M^n_i, g_i)$ with $\|\omega_i\|_{L^2}=1$. Then, applying the functional analysis mentioned above again, after passing to a subsequence, we can find $\omega \in W^{1,2}_H(T^*X)$ such that $\omega_i$ $L^2$-strongly converge to $\omega$ (thus $\|\omega\|_{L^2}=1$) and that $d\omega_i, \delta \omega_i$ $L^2$-weakly converge to $d\omega, \delta \omega$. Roughly speaking, if\footnote{It is unknown whether $H^{1,2}_H=W^{1,2}_H$ for this $X$. See \cite{Giglisurvey} for related discussions.} 
\begin{equation}\label{eq:issue}\omega \in H^{1,2}_H(T^*X),
\end{equation}
then we get the desired lower semicontinuity and $L^2$-strong convergence of eigen-1-forms. Thus the remaining issue is to check (\ref{eq:issue}).

Let us introduce two cases where we already know (\ref{eq:issue}):
\begin{enumerate}
    \item Using results of \cite{CheegerNaber}, (\ref{eq:issue}) was checked in \cite{HondaSpec} if $|\mathrm{Ric}^{g_i}|\le n-1$.
    \item (\ref{eq:issue}) was checked in \cite{HondaMondino} if $\lambda_k^{H,1}(M_i^n, g_i)=0$, namely each $\omega_i$ is a harmonic form.
\end{enumerate}
Since the proof of (2) is closely related to our paper, let us introduce a key idea based on an observation in \cite{HKMPR} to prove (2).

Assuming $\lambda_k^{H,1}(M^n_i, g_i)=0$, take a regular point $x \in X$ and find approximating points $x_i \in M^n_i$ to $x$. Then a quantitative Reifenberg flatness proved in \cite{CheegerColding1} together with the Poincar\'e lemma allows us to find a harmonic function $h_i$ around $x_i$ with 
\begin{equation}\label{eq:harmonic}
    \omega_i=dh_i.
\end{equation} 
Elliptic estimates under a lower Ricci curvature bound (e.g. \cite{CY}) with convergence results \cite{Honda2} yield
\begin{equation}\label{eq:last}
    \omega=dh,\quad \text{for some harmonic function $h$ around $x$.}
\end{equation} 
In particular, we can get better regularity results of $\omega$ around $x$, coming from $h$.

In order to globalize such better regularity results, notice by \cite{CJN} that the singular set of $X$ has null (2-)capacity. Based on this property, using a partition of unity, we can apply cut-and-paste arguments for such $h$, to conclude (\ref{eq:issue}) in this case, namely proving (2).
However, of course, this argument cannot be applied to the general case.
\subsection{AI Disclosure: What does AI propose?}
To overcome the issue explained in the last subsection, ChatGPT-6.3 Astra suggested that the author use the following quantity (and its averaged version, see Definition \ref{def:averaged harmonic}) for a closed Riemannian manifold $(M^n, g)$:
\begin{equation}\label{eq:ener}
 \mathcal{H}(\omega, B_r(x)):=\inf_h\int_{B_r(x)}|\omega-dh|^2\di \haus^n,   
\end{equation}
where the infimum runs over all harmonic functions $h\in H^{1,2}(B_r(x))$. See Definition \ref{def:harmonic}. Of course, (\ref{eq:ener}) vanishes if $\omega$ is harmonic and $B_r(x)$ is contractible. Thus this quantity measures how far we are from (\ref{eq:harmonic}). Moreover:
\begin{itemize}
\item the averaged harmonic energy is lower semicontinuous under $L^2$-weak convergence of one-forms,
\item an $O(r^2)$ bound for this average implies (\ref{eq:issue}) by a cut-and-paste argument as above.
\end{itemize} 
Both observations were also suggested by ChatGPT and had escaped the author.

Based on these ideas, the author checked the arguments, made several simplifications and modifications, and extended the approach to possibly non-compact RCD spaces under the hypotheses of Theorem \ref{thm:spectral}.
In view of the role played by the convergence of heat flows on functions proved in \cite{GMS} (generalizing \cite{Ding1}) in the development of the theory of $\RCD$ spaces, we can expect many applications of the main results of this paper. This is the reason why the author decided to write this short note.

The author wrote the first draft and takes full responsibility for the contents of this paper. The author also used ChatGPT to review the manuscript and propose revisions.\footnote{In an earlier draft I wrote, ``Thus contributions from the author to the paper are few.'' When I asked ChatGPT to read the draft, it suggested that I delete this sentence, on the grounds that my contributions were by no means few. I still think that the hardest part was to come up with the quantity in (\ref{eq:ener}) and to average it over the centres of the balls. So I have followed ChatGPT's advice and deleted the sentence from the text, only to put it back in this footnote. I leave it to the reader to judge.}
\section{\texorpdfstring{Being an element of $H^{1,2}_H$}{Being an element of H-H (1,2)}}
To keep the presentation short, we assume that the reader is familiar with $\RCD$ spaces, including the measured Gromov-Hausdorff distance $\dist_{\mathrm{mGH}}$. See for instance \cite{ambrosio, Giglisurvey, sturmsurvery} as nice surveys and see \cite{GP2} as a nice textbook. 
\subsection{\texorpdfstring{Harmonic energies $\mathcal{H}, \mathcal{AH}$}{Harmonic energies}}
Let $(X, \dist, \meas)$ be an $\RCD(K, N)$ space for some $K \in \mathbb{R}$ and some $N \in [1, \infty)$, with essential dimension $\dim(X)\ge 1$ \cite{BrueSemola}. Recall
\textit{the Hodge energy on an open subset $U$} of $X$ by
    \begin{equation}
        \mathcal{E}(\omega, U) :=\int_{U}\bigl(|d\omega|^2+|\delta \omega|^2\bigr)\di \meas
    \end{equation}
    if $\omega \in H^{1,2}_H(T^*U)$, and $\mathcal{E}(\omega, U)=\infty$ otherwise, where  $\omega$  is said to be in $H^{1,2}_H(T^*U)$ if $\chi \omega \in H^{1,2}_H(T^*X)$ holds for any $\chi \in \mathrm{Lip}_c(U)$ and we have $|\omega|+|d\omega|+|\delta \omega| \in L^2(U)$. Note by \cite{Gigli1} that $d\omega, \delta \omega$ are well-defined on $U$ by locality, that we can also define $W^{1,2}_H(T^*U)$ similarly, and that the Bochner inequality with good cut-off functions \cite[Lemma 3.2]{MN} shows: if $\mathcal{E}(\omega, U)<\infty$, then
    \begin{equation}
        \int_V|\nabla \omega|^2\di \meas<\infty, \quad \text{for any $V \Subset U$, quantitatively.}
    \end{equation}
\begin{definition}[Harmonic energy]\label{def:harmonic}
    For any $\omega \in L^2(T^*U)$ for some open subset $U$ of $X$, define \textit{the harmonic energy on $U$} by
    \begin{equation}
        \mathcal{H}(\omega, U):=\inf_h\int_{U}\left| \omega- d h\right|^2\di \meas,
    \end{equation}
    where the infimum runs over all harmonic functions $h$ on $U$ in the sense: $h \in D(\Delta, U) (\subset H^{1,2}(U))$ with $\Delta h=0$.
\end{definition}
It is trivial by definitions that 
\begin{equation}\label{eq:scaling}
    \mathcal{H}(\omega, V) \le \mathcal{H}(\omega, U) \le \|\omega\|^2_{L^2(U)},\quad \text{for all open subsets $V\subset U$.}
\end{equation}

\begin{definition}[Averaged harmonic energy]\label{def:averaged harmonic}
Let $U$ be an open subset of $X$, let $r>0$ and let $V$ be a Borel subset of $U$ with $B_r(V)\subset U$\wordfix{.}
    For any $\omega \in L^2(T^*U)$, define \textit{the averaged harmonic energy on $V$} by
    \begin{equation}
        \mathcal{AH}(\omega,V, r):=\int_V\frac{\mathcal{H}(\omega, B_r(x))}{\meas (B_r(x))}\di \meas(x).
    \end{equation}
\end{definition}
\subsection{\texorpdfstring{Lower semicontinuity of $\mathcal{H}$ and $\mathcal{AH}$.}{Lower semicontinuity of the harmonic energies}}
In this subsection, let us fix a pointed measured Gromov-Hausdorff (pmGH) convergent sequence of pointed $\RCD(K, N)$ spaces for some $K \in \mathbb{R}$ and some $N \in [1, \infty)$:
\begin{equation}\label{eq:noncollapsed}
        (X_i, \dist_i, \meas_i, x_i) \stackrel{\mathrm{pmGH}}{\to} (X, \dist, \meas, x).
    \end{equation}
    Recall that essential dimensions $\dim (X_i)$ are, in general, lower semicontinuous,
    due to \cite[Proposition 3.78]{Honda2} and
    \cite[Theorem 1.5]{Kita} (see also \cite[Remark 5.20]{AHPT}). Based on this, we provide the following:
    \begin{definition}[Non-collapsed sequence]
        The sequence (\ref{eq:noncollapsed}) is said to be \textit{non-collapsed} if
    \begin{equation}
        \dim (X_i)=\dim (X),\quad \text{for any sufficiently large $i$.}
    \end{equation}
    \end{definition}
    This notion is used in the following proposition,  
    which will be used in the proofs of the main results.
\begin{proposition}[Local $L^2$-strong compactness]\label{prop:compact}
Let $\omega_i \in H^{1,2}_H(T^*B_1(x_i))$ be a sequence with $\sup_i\|\omega_i\|_{H^{1,2}_H(B_1(x_i))}<\infty$. Assume that (\ref{eq:noncollapsed}) is non-collapsed. Then after passing to a subsequence, there exists $\omega \in W^{1,2}_H(T^*B_1(x))$ such that $\omega_i, d\omega_i, \delta \omega_i$ $L^2$-weakly converge to $\omega, d\omega, \delta \omega$ on $B_1(x)$, respectively and that $\omega_i$ $L^2$-strongly converge to $\omega$ on $B_s(x)$ for any $s \in (0,1)$.
\end{proposition}
\begin{proof}
    This follows from the same arguments as in \cite[Theorems 6.9 and 7.3]{Honda3} after Lipschitz cut-offs based on \cite{AmbrosioHonda} (see also \cite{Honda2} and the proof of Corollary \ref{cor:mosco}).\footnote{The proof of \cite[Theorem 6.1]{HZ}, which is based on the same argument as in \cite[Theorems 6.9 and 7.3]{Honda3} on a fixed compact space, can be adapted to our pmGH convergent sequence. To get the $L^2$-strong compactness, the key property is a locally uniform upper bound on the connection energies.} 
\end{proof}
\begin{proposition}[Lower semicontinuity of $\mathcal{H}$]\label{prop:lower h}
    Let $\omega_i \in L^{2}(T^*B_1(x_i))$ be a sequence converging $L^2$-weakly to $\omega \in L^2(T^*B_1(x))$ on $B_1(x)$.
    Then
    \begin{equation}\label{eq:lower}
        \liminf_{i\to \infty}\mathcal{H}(\omega_i, B_1(x_i))\ge \mathcal{H}(\omega, B_1(x)).
    \end{equation}
\end{proposition}
\begin{proof}
Pass to a subsequence realizing the liminf in (\ref{eq:lower}).   Find $h_i \in D(\Delta_{i}, B_1(x_i))$ with $\Delta_{i}h_i=0$ on $B_1(x_i)$ and 
    \begin{equation}\label{eq:conv}
        \mathcal{H}(\omega_i, B_1(x_i))-\int_{B_1(x_i)}|\omega_i-dh_i|^2\di \meas_{X_i} \to 0.
    \end{equation}
We may assume $\int_{B_1(x_i)}h_i\di \meas_i=0$. Since (\ref{eq:conv}) gives $\sup_i\|dh_i\|_{L^2}<\infty$, the Poincar\'e inequality gives $\sup_i\|h_i\|_{H^{1,2}(B_1(x_i))}<\infty$. By \cite[Theorem 4.2 and Corollary 4.5]{AmbrosioHonda2}, up to a subsequence $h_i$ converge $H^{1,2}$-weakly to a harmonic function $h$ on $B_1(x)$. Thus $\omega_i-dh_i$ converge $L^2$-weakly to $\omega-dh$ and
    \begin{equation}
        \liminf_{i \to \infty}\mathcal{H}(\omega_i, B_1(x_i))\ge \int_{B_1(x)}|\omega-dh|^2\di \meas_X \ge \mathcal{H}(\omega, B_1(x)),
    \end{equation}
    which completes the proof.
\end{proof}
\begin{corollary}[Lower semicontinuity of $\mathcal{AH}$]\label{cor:lower ah}
    Let $\omega_i \in L^{2}(T^*B_1(x_i))$ be a sequence converging $L^2$-weakly to $\omega \in L^2(T^*B_1(x))$ on $B_1(x)$.
    Then
    \begin{equation}
        \liminf_{i \to \infty}\mathcal{AH}(\omega_i, B_s(x_i), r) \ge \mathcal{AH}(\omega, B_s(x), r)
    \end{equation}
    for all $s \in (0,1)$ and $r \in (0, 1-s)$.
\end{corollary}
\begin{proof}
This is a direct consequence of Proposition \ref{prop:lower h} with Fatou's lemma for weakly convergent measures (see for example \cite[Lemma 1.3]{Brue}).    
\end{proof}
\subsection{Energy estimates}
\begin{proposition}[Energy estimate I for $\mathcal{H}$]
    For all $\epsilon \in (0, 1)$ and $N \in [1, \infty)$, there exist  $\delta=\delta(N, \epsilon)>0$ and $C=C(N, \epsilon)>1$ such that the following hold. Let $(X, \dist, \meas, x)$ be a pointed $\RCD(-N, N)$ space of $n=\mathrm{dim}(X) \ge 1$. If 
    \begin{equation}
\dist_{\mathrm{mGH}}\left(\left(\bar B_2(x), \frac{\meas}{\meas(B_2(x))}\right), \left(\bar B_2(0_n), \frac{\haus^n}{2^n\omega_n}\right)\right)\le \delta,
    \end{equation}
    then 
    \begin{equation}
        \mathcal{H}\left(\omega, B_{\frac{1}{2}}(x)\right)\le \epsilon \mathcal{H}(\omega, B_1(x))+C\mathcal{E}(\omega, B_2(x)),\quad \text{for any $\omega \in L^2(T^*B_2(x))$.}
    \end{equation}
\end{proposition}
\begin{proof}
    We argue by contradiction. If the assertion fails, there exist $\epsilon>0$ and sequences of:
    \begin{itemize}
        \item positive real numbers $\delta_i \to 0^+$;
        \item pointed $\RCD(-N, N)$ spaces $(X_i, \dist_i, \meas_i, x_i)$ with fixed  $n=\dim(X_i)\ge1$, $\meas_i(B_2(x_i))=2^n\omega_n$ and 
        \begin{equation}
\dist_{\mathrm{mGH}}\left(\left(\bar B_2(x_i), \meas_i\right), \left(\bar B_2(0_n), \haus^n\right)\right)\le \delta_i
        \end{equation}
        \item $\omega_i \in H^{1,2}_H(T^*B_2(x_i))$ with
        \begin{equation}
            \mathcal{H}\left(\omega_i, B_{\frac{1}{2}}(x_i)\right) \mathrel{\mathfix{>}} \epsilon \mathcal{H}(\omega_i, B_1(x_i))+\frac{1}{\delta_i}\mathcal{E}(\omega_i, B_2(x_i))
        \end{equation}
    \end{itemize}
    Thus, after multiplying $\omega_i$ by a constant, with no loss of generality (recall (\ref{eq:scaling})), we can further assume
    \begin{equation}\label{eq:energy 0}
         \mathcal{H}(\omega_i, B_1(x_i))=1,\quad \mathcal{E}(\omega_i, B_2(x_i)) \to 0
    \end{equation}
    and
    \begin{equation}\label{eq:positive lower}
        \mathcal{H}\left(\omega_i, B_{\frac{1}{2}}(x_i)\right) \ge \epsilon.
    \end{equation}
    Choose a harmonic function $h_i \in D(\Delta_i, B_1(x_i))$ with
    \begin{equation}
        \|\xi_i\|_{L^2(B_1(x_i))} \le 1+\frac{1}{i},\quad \text{where $\xi_i:=\omega_i-dh_i$.}
    \end{equation}
     Since $dh_i$ belongs locally to $H^{1,2}_H$ (apply a good cut-off to $h_i$) and is closed and co-closed, we have
     \begin{equation}
         \mathcal{E}(\xi_i, B_1(x_i)) \to 0, \quad \mathcal{H}(\xi_i, B_s(x_i))=\mathcal{H}(\omega_i, B_s(x_i)),\quad \text{for any $s \in (0,1]$.}
     \end{equation}
     Thus, thanks to Proposition \ref{prop:compact} with (\ref{eq:energy 0}), after passing to a subsequence, there exists $\xi \in L^2_{\mathrm{loc}}(T^*B_1(0_n))$ 
    such that $\xi_i$ $L^2$-strongly converge to $\xi$ on $B_s(0_n)$ for any $s \in (0, 1)$, and that 
    \begin{equation}
        d\xi=0,\quad \delta\xi=0,\quad \text{on $B_1(0_n)$, in a weak sense.}
    \end{equation}
    Thus the elliptic regularity theory allows us to conclude $\xi \in C^{\infty}(T^*B_1(0_n))$ with $d\xi=0$ and $\delta \xi=0$ on $B_1(0_n)$ in the smooth sense. In particular, there exists $\phi \in C^{\infty}(B_1(0_n))$ such that $\xi=d\phi$ holds, thus $\phi$ is harmonic. Therefore, it follows from \cite[Corollary 4.12]{AmbrosioHonda2} that there exists a sequence $\phi_i \in D(\Delta_i, B_{\frac{2}{3}}(x_i))$ such that $\Delta_{i}\phi_i=0$ and that $\phi_i$ $H^{1,2}$-strongly converge to $\phi$ on $B_{\frac{2}{3}}(0_n)$. Thus
    \begin{equation}
\mathcal{H}\left(\omega_i,B_{1/2}(x_i)\right)=\mathcal{H}\left(\xi_i,B_{1/2}(x_i)\right)
\le \int_{B_{1/2}(x_i)}|\xi_i-d\phi_i|^2\di\meas_i\longrightarrow 0,
    \end{equation}
    which contradicts (\ref{eq:positive lower}).
\end{proof}
Applying the proposition above after rescaling the metric by $r^{-1}$ (so $\mathcal H$ and $\mathcal E$ scale by $r^2$ and $r^4$, respectively, for the fixed measure), we obtain the following.
\begin{corollary}[Energy estimate II for $\mathcal{H}$]\label{cor:energy}
For all $\epsilon \in (0, 1)$, $K \in \mathbb{R}$ and $N \in [1, \infty)$, there exist $\delta=\delta(\epsilon, K, N)>0$, $r_0=r_0(\epsilon, K, N)>0$ and $C=C(\epsilon, K, N)>1$ such that the following hold. Let $(X, \dist, \meas, x)$ be a pointed $\RCD(K, N)$ space of $n=\dim(X) \ge 1$. If
\begin{equation}
\dist_{\mathrm{mGH}}\left(\left(\bar B_{2r}(x), \frac{1}{r}\dist, \frac{\meas}{\meas(B_{2r}(x))}\right), \left(\bar B_{2}(0_n), \frac{\haus^n}{2^n\omega_n}\right)\right)\le \delta ,
\end{equation}
for some $r \in (0, r_0]$, then
\begin{equation}
        \mathcal{H}\left(\omega, B_{\frac{r}{2}}(x)\right)\le \epsilon \mathcal{H}(\omega, B_r(x))+Cr^2\mathcal{E}(\omega, B_{2r}(x)), \quad \text{for any $\omega \in L^2(T^*B_{2r}(x))$.}
    \end{equation}
\end{corollary}
Finally we focus on $\mathcal{AH}$.
\begin{proposition}[Energy estimate for $\mathcal{AH}$]\label{prop:energy}
For all $K \in \mathbb{R}$ and $N \in [1, \infty)$, there exists $\delta=\delta(K,N) >0$ such that the following hold: Let $(X, \dist, \meas)$ be an $\RCD(K, N)$ space of $n=\dim(X) \ge 1$,
let $U$ be an open subset of $X$, let $V$ be a Borel subset of $U$ with $B_{2r}(V)\subset U$ for some $r \in (0, 1]$, and let $\omega\in L^2(T^*U)$. If 
\begin{equation}\label{eq:88}
\dist_{\mathrm{mGH}}\left(\left(\bar B_{2s}(x), \frac{1}{s}\dist, \frac{\meas}{\meas(B_{2s}(x))}\right), \left(\bar B_{2}(0_n), \frac{\haus^n}{2^n\omega_n}\right)\right)\le \delta  \quad \text{for all $x\in V$ and $0<s\le r$,}
\end{equation}
then
\begin{equation}
    \mathcal{AH}\left(\omega, V, s\right) \le C(K,N)s^2\left(\mathcal{E}(\omega, U)+\frac{1}{r^{2}}\|\omega\|_{L^2(U)}^2\right),\quad \text{for any $s \in \left(0, \frac{r}{2}\right]$.}
\end{equation}
\end{proposition}
\begin{proof}
    For $\epsilon\in(0,1)$ choose $\delta,r_0$ as in Corollary \ref{cor:energy} and put $a=\min\{r/2,r_0\}$. For $0<s\le a$, by Corollary \ref{cor:energy} with (\ref{eq:induction}),  we have\footnote{We immediately use the following here: for any Borel subset $V$ of $X$, $r \in (0,1]$ and $f \in L^1_{\mathrm{loc}}(X)$,
    \begin{equation}\label{eq:induction}
        \int_V|f_r|\di \meas \le C\int_{B_r(V)}|f|\di \meas, \quad \text{where} \quad f_r(x):=\fint_{B_r(x)}f\di \meas.
    \end{equation}
    Note that this mollification played key roles previously,
see for example \cite{Honda2} and \cite[Subsection 5.3]{AHPT}.}
    \begin{align}\label{al:induction}
        \mathcal{AH}\left(\omega, V, \frac{s}{2}\right) &\le C(K, N)\epsilon \mathcal{AH}(\omega, V, s)+C( \epsilon, K, N)s^2\mathcal{E}(\omega, B_{2s}(V)) \nonumber \\
        &\le C(K, N)\epsilon \mathcal{AH}(\omega, V, s)+C( \epsilon, K, N)s^2 \mathcal{E}(\omega, U).
    \end{align}
Choose $\epsilon$ so that $4C(K,N)\epsilon<1$. Dividing (\ref{al:induction}) by $(s/2)^2$ and iterating up to a scale in $(a/2,a]$ proves the assertion, since (\ref{eq:scaling}) and (\ref{eq:induction}) give $\mathcal{AH}(\omega,V,t)\le C(K,N)\|\omega\|_{L^2(U)}^2$ for $0<t\le r/2$ and $a\ge c(K,N)r$.
\end{proof}

\subsection{Stability}
\begin{proposition}[From $\mathcal{AH}$ to $H^{1,2}_H$]\label{prop:h12}
    Let $(X, \dist, \meas)$ be an $\RCD(K, N)$ space for some $K \in \mathbb{R}$ and some $N \in [1, \infty)$, let $U$ be a bounded open subset of $X$ and let $\omega \in L^2(T^*X)$ with $B_r(\supp (\omega))\Subset U$ for some $r \in (0,1]$. If for some $C>0$
    \begin{equation}
        \mathcal{AH}(\omega, B_r(\supp (\omega)), s) \le Cs^2, \quad \text{for any $s \in (0, r]$,}
    \end{equation}
    then $\omega \in H^{1,2}_H(T^*X)$.
\end{proposition}
\begin{proof}
    For a fixed small $s>0$, take a maximal $s$-separated subset $\{x_i\}_i$ of $\supp (\omega)$ which is finite because $U$ is bounded.  The Bishop-Gromov inequality shows 
    \begin{equation}\label{eq:sum}
        \sharp \{j \in \mathbb{N}| B_{10s}(x_i) \cap B_{10s}(x_j) \neq \emptyset \} \le C(N), \quad \text{for any $i$.}
    \end{equation}   Since $B_{2s}(x_i) \subset B_{3s}(y)$ for any $y \in B_s(x_i)$, (\ref{eq:scaling}) yields
    \begin{equation}
        \mathcal{H}(\omega, B_{2s}(x_i))\le \fint_{B_{s}(x_i)}\mathcal{H}(\omega, B_{3s}(y)) \di \meas(y)\le C(N)\mathcal{AH}(\omega, B_s(x_i), 3s).
    \end{equation}
Taking the sum with respect to $i$ with (\ref{eq:sum}) proves
    \begin{equation}
        \sum_j\mathcal{H}(\omega, B_{2s}(x_j))\le Cs^2.
    \end{equation}
Find $h_i \in D(\Delta, B_{2s}(x_i))$ with $\Delta h_i=0$ and 
    \begin{equation}
        \sum_j\int_{B_{2s}(x_j)}|\omega-dh_j|^2\di \meas \le Cs^2.
    \end{equation}
    Consider a standard construction of a partition of unity $\{\rho_i\}_i$ associated with $\{B_{2s}(x_i)\}_i$, with $0\le\sum_i\rho_i\le1$, $\sum_i\rho_i=1$ near $\supp(\omega)$, $\supp (\rho_i) \Subset B_{2s}(x_i)$ and $|\nabla \rho_i| \le \frac{C(K, N)}{s}$. Then 
    $\omega_s:=\sum_j\rho_jdh_j \in H^{1,2}_H(T^*X)$ with $\sup_{0<s<r/3} \|\omega_s\|_{H^{1,2}_H(X)}<\infty$ because
    \begin{align}
        d \omega_s=\sum_j d\rho_j\wedge dh_j=\sum_jd\rho_j\wedge (dh_j-\omega), \quad\delta\omega_s=-\sum_j\langle d\rho_j, dh_j\rangle=-\sum_j\langle d\rho_j, dh_j-\omega\rangle,
    \end{align}
    where we immediately used calculus formulae in \cite{Gigli1} and the fact that $\sum_jd\rho_j=0$ on $\supp (\omega)$, thus
    \begin{equation}
        \mathcal{E}(\omega_s, X) \le \frac{C}{s^2}\sum_j\int_{B_{2s}(x_j)}|\omega-dh_j|^2\di \meas_X \le C.
    \end{equation}
    Since $\|\omega_s-\omega\|_{L^2}^2\le \sum_j\int_{B_{2s}(x_j)}|\omega-dh_j|^2\di\meas\to0$ as $s \to 0^+$, we have $\omega \in H^{1,2}_H(T^*X)$.
\end{proof}
We are ready to introduce a main result.
\begin{theorem}[Stability of $H^{1,2}_H$]\label{thm:spectral}
    Consider (\ref{eq:noncollapsed}) and assume that all $X_i, X$ are non-collapsed, namely their reference measures are Hausdorff measures of dimension $N$, and that the singular set $\mathcal{S}$ of $X$ has zero $2$-capacity.\footnote{It is conjectured that we can drop the last assumption about null capacity if $\partial X=\emptyset$, namely results of \cite{CJN} should be generalized to non-collapsed RCD spaces (see also \cite{BNS}).}
    Let $\omega_i \in H^{1,2}_H(T^*X_i)$ with $\sup_i\|\omega_i\|_{H^{1, 2}_H(X_i)}<\infty$, and let $\omega \in L^2(T^*X)$ be the $L^2$-weak limit. Then $\omega \in H^{1,2}_H(T^*X)$, it is the $L^2_{\mathrm{loc}}$-strong limit of $\omega_i$ and $d\omega_i, \delta \omega_i$ $L^2$-weakly converge to $d \omega, \delta \omega$ on $X$, respectively.
\end{theorem}
\begin{proof}
We follow \cite[Proposition 5.2]{HondaMondino}, using Proposition \ref{prop:h12} (see also \cite{HondaSun}). By Proposition \ref{prop:compact} and uniqueness of the weak limit, we already have all the assertions except for $\omega\in H^{1,2}_H(T^*X)$. In particular $\omega\in W^{1,2}_H(T^*X)$. We divide the proof into two cases.

\textbf{Case 1}: \textit{$\sup_i\|\omega_i\|_{L^{\infty}(B_R(x_i))}<\infty$ for any $R>0$.}

Note that in this case we have $\omega \in L^{\infty}_{\mathrm{loc}}(T^*X)$.
Let 
\begin{equation}
    U=\{y\in X:\vartheta_N(y)>1-\tau\}, \quad \vartheta_N(y):=\lim_{r\to 0^+}\frac{\haus^N(B_r(y))}{\omega_Nr^N},
\end{equation}
where $\tau>0$ is a fixed sufficiently small number. The Bishop--Gromov inequality shows the lower semicontinuity of $\vartheta_N$, in particular, $U$ is open. By assumption
\begin{equation}\label{eq:cap}
\mathrm{Cap}_2(X\setminus U)=0.
\end{equation}
 Fixing $\phi \in \mathrm{Lip}_c(U)$, let us prove 
 \begin{equation}\label{eq:hreg}
     \phi \omega \in H^{1,2}_H(T^*X).
 \end{equation}
Fix $\delta$ as in Proposition \ref{prop:energy} and take a small $r>0$. Cover $\supp\phi$ by finitely many balls $B_r(y_j)\Subset U$, and take $y_{i,j} \in X_i\to y_j$. By \cite{DG,KM}, we have for any sufficiently large $i$, (\ref{eq:88}) holds with $V=B_r(y_{i,j})$ and $n=N$.
Take uniformly bounded, equi-Lipschitz approximations $\phi_i$ to $\phi$ constructed in \cite[Lemma 2.10]{AmbrosioHonda2}. By Proposition \ref{prop:energy} and Corollary \ref{cor:lower ah}, for $0<s\le r/2$,
\[
\mathcal{AH}(\phi\omega,B_r(y_j),s)
\le\liminf_{i \to \infty}\mathcal{AH}(\phi_i\omega_i,B_r(y_{i,j}),s)\le C_\phi s^2.
\]
Summing over $j$ gives the same bound on a neighbourhood of $\supp(\phi\omega)$. Proposition \ref{prop:h12} now gives (\ref{eq:hreg}).

For $\chi\in\mathrm{Lip}_c(X)$ take $0\le\rho_j\le1$ in $\mathrm{Lip}_c(U)$ tending to $1$ a.e.\ on $\supp\chi$ with bounded $H^{1,2}$-norm, by (\ref{eq:cap}). Then $\chi\rho_j\omega$ belong to $H^{1,2}_H(T^*X)$ by (\ref{eq:hreg}) and are bounded there by the product rules and local boundedness of $\omega$. Thus $\chi\omega\in H^{1,2}_H(T^*X)$. Taking cut-offs $\chi$ tending to $1$ with $0\le\chi\le1$ and $|\nabla\chi|\le1$ proves the assertion since $\omega\in W^{1,2}_H(T^*X)$.

\textbf{Case 2}: \textit{General case.}

Consider $h_t^{H,1}\omega_i$ and notice by the general theory of gradient flow: 
\begin{equation}
    \|h_t^{H,1}\omega_i-\omega_i\|_{L^2}^2\le \mathcal{E}(\omega_i, X_i)t, \quad \text{for any $t>0$.}
\end{equation}
For fixed $t>0$, \cite[Theorem 6.9]{Braun} gives uniform quantitative local $L^\infty$ bounds for $h_t^{H,1}\omega_i$ (see also \cite[Lemma 2.7]{BGHZ}). By energy contraction and Proposition \ref{prop:compact}, after passing to a diagonal subsequence, with no loss of generality we can assume that $h^{H,1}_{j^{-1}}\omega_i$ $L^2_{\mathrm{loc}}$-strongly converge to some $\eta_j \in L^2 \cap L^{\infty}_{\mathrm{loc}}(T^*X)$ with
\begin{equation}
    \|\eta_j-\omega\|_{L^2(T^*X)}^2\le \frac{C}{j}.
\end{equation}
Since \textit{Case 1} shows $\eta_j \in H^{1,2}_H(T^*X)$ with $\sup_j\|\eta_j\|_{H^{1,2}_H}<\infty$, letting $j \to \infty$ proves the assertion.

\end{proof}
Thanks to \cite{AmbrosioHonda} with the same arguments as in \cite{Honda3}, the theorem above yields the following.
\begin{corollary}[Mosco convergence]\label{cor:mosco}
    Under the same setting as in Theorem \ref{thm:spectral}, $\mathcal{E}(\cdot, X_i)$ Mosco converge to $\mathcal{E}(\cdot, X)$. 
\end{corollary}
\begin{proof}
Theorem \ref{thm:spectral} shows
\begin{equation}
    \liminf_{i\to \infty}\mathcal{E}(\omega_i, X_i)\ge \mathcal{E}(\omega, X),\quad \text{whenever $\omega_i$ $L^2$-weakly converge to $\omega$.}
\end{equation}
Conversely, approximate each $f\in\mathrm{Test}F(X)$ by equi-Lipschitz test functions $f_i$ with $f_i,df_i,\Delta_i f_i$ converging $L^2$-strongly to $f,df,\Delta f$, respectively, see \cite{AmbrosioHonda}. Let us briefly explain the construction, since this is a typical application of the convergence of heat flows on functions, which also motivated the present paper.

Since $f$ itself is Lipschitz and bounded, we can easily find an equi-Lipschitz and equi-bounded sequence $g_i \in \mathrm{Lip} \cap H^{1,2}(X_i)$ $H^{1,2}$-strongly converging to $f$ on $X$. Notice that for all $t>0$,  $h_{i, t} g_i$ $H^{1,2}$-strongly converge to $h_tf$ on $X$, and $\Delta_ih_{i, t} g_i$ $H^{1,2}$-strongly converge to $\Delta h_tf$ on $X$. Thus, choosing a suitable sequence $t_i \to 0^+$, $f_i=h_{i, t_i}g_i$ provides a desired sequence. 

For two such functions $f,g$, the product rules give the $L^2$-strong convergence for $f_i\,dg_i$, its exterior derivative and its codifferential. By linearity and density, for any $\omega\in H^{1,2}_H(T^*X)$ we thus have
\begin{equation}
    \limsup_{i\to \infty}\mathcal{E}(\omega_i, X_i)\le \mathcal{E}(\omega, X),\quad \text{for some $\omega_i \in H^{1,2}_H(T^*X_i)$ converging $L^2$-strongly to $\omega$.}
\end{equation}
Thus we have the assertion.
%The first statement is a direct consequence of Theorem \ref{thm:spectral}. The last statement is valid if $\omega_i$ is $L^2$-strong convergent, due to proofs of \cite[Theorem 2.4]{KuwaeShioya} (see also \cite[Corollary 2.6.1]{Mosco}).
%In order to check this $L^2$-strong convergence under the $L^2$-weak convergence of $\omega_i,$ first take a $L^2$-strong convergent sequence $\eta_i \in L^2(T^*X_i)$ to $\eta \in L^2(T^*X)$. Since 
%\begin{align}
    %\int_{X_i}\langle \eta_i, h^{H,1}_{\mathbb{X}_i, t}\omega_i\rangle\di \meas_{X_i}=\int_{X_i}\langle h^{H,1}_{\mathbb{X}_i, t}\eta_i, \omega_i\rangle\di \meas_{X_i} \to \int_X\langle h^{H,1}_{\mathbb{X}, t}\eta, \omega\rangle \di \meas_X=\int_X\langle \eta, h^{H,1}_{\mathbb{X}, t}\omega\rangle \di \meas_X,
%\end{align}
%we obtain that $h^{H,1}_{\mathbb{X}_i, t}\omega_i$ $L^2$-weakly converge to $h^{H,1}_{\mathbb{X}, t}\omega$ on $X$. Theorem \ref{thm:spectral} allows us to conclude that they are  $L^2_{\mathrm{loc}}$-strong convergent. In order to improve this to the globally $L^2$-strong one, we apply a Gaussian estimate for the heat flow associated with the Hodge energy in \cite{Braun} to localize our setting, as in the case of functions. Thus we conclude.
\end{proof}
Finally let us complete the proof of Theorem \ref{thm:spectral intro}.

\begin{proof}[Proof of Theorem \ref{thm:spectral intro}]
By \cite[Theorems 1.7 and 1.9]{CJN} (see also \cite[Proposition 5.2]{HondaMondino}), $X$ satisfies the assumptions of Theorem \ref{thm:spectral}. Thus we conclude by Corollary \ref{cor:mosco}.
\end{proof}
\begin{remark}
    It is conjectured that the same conclusion of Theorem \ref{thm:spectral} holds even if $\partial X \neq \emptyset$.
\end{remark}
Let us end this paper with a local version, cf.\ \cite[Theorem 4.4]{AmbrosioHonda2} for functions. We understand the local Hodge Laplacian in the weak sense, testing against compactly supported $H^{1,2}_H$ one-forms in the ball.
 \begin{theorem}[Stability of Sobolev one-forms]
     In the same setting as in Theorem \ref{thm:spectral}, let us consider $\eta_i\in H^{1,2}_H(T^*B_1(x_i))$ with $\sup_i\|\eta_i\|_{H^{1,2}_H(B_1(x_i))}<\infty$. Then after passing to a subsequence, there exists $\eta \in H^{1,2}_H(T^*B_1(x))$ such that $\eta_i$ $L^2$-strongly converge to $\eta$ on $B_s(x)$ for any $s \in (0,1)$ and that $d\eta_i, \delta \eta_i$ $L^2$-weakly converge to $d\eta, \delta\eta$ on $B_1(x)$, respectively. Moreover if $\eta_i \in D(\Delta^{H,1}_i, B_1(x_i))$ with $\sup_i\|\Delta^{H,1}_i\eta_i\|_{L^2(B_1(x_i))}<\infty$, then $\eta\in D(\Delta^{H,1},B_1(x))$ and $\Delta^{H, 1}_i\eta_i$ $L^2$-weakly converge to $\Delta^{H,1}\eta$ on $B_1(x)$, and $d\eta_i, \delta \eta_i$ $L^2$-strongly converge to $d\eta, \delta\eta$ on $B_s(x)$ for any $s \in (0,1)$, respectively.
 \end{theorem}
\begin{proof}
Apply Proposition \ref{prop:compact} and then Theorem \ref{thm:spectral} to cut-offs of $\eta_i$ to get the first assertion. 
To show the remaining statements, take a weak limit $F$ of $\Delta_i^{H,1}\eta_i$ along a further subsequence. For any compactly supported one-form $\zeta\in H^{1,2}_H$ in $B_1(x)$, Corollary \ref{cor:mosco} and Theorem \ref{thm:spectral} give a recovery sequence with $\zeta_i$, $d\zeta_i$ and $\delta \zeta_i$ all converging strongly in $L^2$. Multiplying by uniformly Lipschitz cut-offs, with no loss of generality, we can assume for some $r \in (0,1)$ that $\supp(\zeta_i) \subset B_r(x_i)$ holds for any $i$. Thus
\begin{align}
    \int_X\langle F, \zeta\rangle \di \meas=\lim_{i\to \infty}\int_{X_i}\langle \Delta^{H,1}_i\eta_i, \zeta_i\rangle\di\meas_i&=\lim_{i\to \infty}\int_{X_i}\left(\langle d\eta_i, d\zeta_i\rangle+\delta\eta_i\cdot \delta\zeta_i\right)\di\meas_i\nonumber \\
    &=\int_X\left(\langle d\eta, d\zeta\rangle+\delta \eta \cdot \delta \zeta \right)\di \meas
\end{align}
which shows $\eta\in D(\Delta^{H,1},B_1(x))$ with $F=\Delta^{H,1}\eta$.
Finally, take $0<s<t<1$, $\zeta$ to be a cut-off of $\eta$ equal to $\eta$ on $B_t(x)$, and $\chi_i$ to be uniformly Lipschitz cut-offs for $B_s(x_i)$ in $B_t(x_i)$. 
Then, testing against $\chi_i^2(\eta_i-\zeta_i)$, we have
\begin{align}
&\int_{X_i}\chi_i^2\left(|d(\eta_i-\zeta_i)|^2+|\delta (\eta_i-\zeta_i)|^2\right)\di \meas_i \nonumber \\
&=-\int_{X_i}\left(\langle d\zeta_i, \chi_i^2d(\eta_i-\zeta_i)\rangle +\chi_i^2\cdot\delta \zeta_i\cdot \delta\left(\eta_i-\zeta_i\right)\right)\di \meas_i+o(1) \to 0   
\end{align}
which completes the proof.
\end{proof}
\bibliographystyle{amsalpha}

\bibliography{HZ}
\end{document}